\documentclass{amsart}
\usepackage{graphicx} 
\usepackage{amsmath}
\usepackage{mathtools}
\usepackage{amssymb}
\usepackage{alphabeta}
\usepackage{amsthm}
\usepackage{enumitem}
\usepackage{mathrsfs}
\usepackage{pgfplots}
\usepackage{tikz-cd}
\usepgfplotslibrary{fillbetween}
\pgfplotsset{compat=1.18}
\numberwithin{equation}{section}
\usepackage{tikz}
\usetikzlibrary{arrows.meta, positioning, calc}

\numberwithin{figure}{section}
\usetikzlibrary{intersections, calc, arrows.meta}
\newtheorem*{theorem*}{Theorem}
\theoremstyle{plain}
\newtheorem{theorem}{Theorem}
\newtheorem{proposition}{Proposition}[section]
\newtheorem{lemma}[proposition]{Lemma}

\theoremstyle{definition}

\newtheorem*{remark*}{Remark}
\usepackage{tikz-cd}
\usepackage{geometry}
\newenvironment{theoremrestated}[1]{%
  \begingroup
  \renewcommand{\thetheorem}{\ref{#1}}%
  \begin{theorem}
}{%
  \end{theorem}
  \endgroup
}

\newcommand{\e}{\varepsilon}

\newcommand{\R}{\mathbb{R}}

\renewcommand{\leq}{\leqslant}
\renewcommand{\geq}{\geqslant}

\newtheorem{citedtheorem}{Theorem}[section]

\title{Weak Banach Mazur Distance estimates of finite dimensional Banach spaces }
\author{Emmanouil Stavrakakis}
\address{École Normale Supérieure de Lyon, Université Lyon 1, Centrale Lyon, INSA Lyon, Université Jean Monnet, CNRS, ICJ UMR5208, 69622 Villeurbanne, France}
\email{stavrakakis@math.univ-lyon1.fr}

\date{\today}

\begin{document}
\begin{abstract}
 In this note, we prove that all Banach spaces $X,Y$ of dimension $n$ have weak Banach Mazur distance at most $O(n^{5/6})$ up to logarithmic factors. This result improves the previous best known bound, which was of order $O(n^{13/14})$ up to logarithmic factors, due to M.Rudelson. We also prove a trichotomy theorem on embeddings of the classical spaces $\ell _{\infty}^m$ and $\ell _2^m$ into $X$ and its dual space $X^*$, for any Banach space $X$ of dimension $n$, which improves a previous theorem of the same flavour.
\end{abstract}

\maketitle
\begingroup
\renewcommand{\thefootnote}{}
\footnotetext{This work has
benefited from state aid
managed by the French National Research Agency as part of the France 2030 program
bearing the reference ANR-21-SFRI-
0001}
\endgroup

\section{Introduction and main results}
Let $X$ and $Y$ be two finite dimensional Banach spaces with $\dim X=\dim Y=n$. The \textit{weak factorization norm} or \textit{factorization cost} of the identity operator of $X$ through $Y$ is defined as 
$$q(X,Y)=\inf \int _{\Omega}\|S(\omega)\|\cdot \|T(\omega )\|d\omega, $$
where the infimum is taken over all measure spaces $\Omega $ and all measurable functions $T:\Omega \to \mathcal{L}(X,Y)$, $S:\Omega \to \mathcal{L}(Y,X)$ such that $$\int _{\Omega}S(\omega)\circ T(\omega )d\omega =\mathrm{Id}_X.$$ We may then define the \textit{weak Banach Mazur distance} of $X$ and $Y$ as 
$$d_w(X,Y)=\max \{q(X,Y),q(Y,X)\}.$$ This definition was introduced by N. Tomczak-Jaegermann in \cite{jaegermann84} and it is a variant of the standard \textit{Banach Mazur distance}, which is defined as $$d(X,Y)=\inf \{\|T\|\cdot \|T^{-1}\|,T:X\to Y \text{ linear invertible}\}.$$ One can easily see that we always have $d_w(X,Y)\leq d(X,Y)$ and that if at least one of the spaces is Euclidean, then the two distances coincide (see \cite{jaegermann84} for further illustration). It is also worth mentioning that this variant makes sense even if $\dim X\neq \dim Y$. Let us note that equivalently, we may write $$q(X,Y)=\inf \bigg \{\sum _{i=1}^m\|T_i\|\|S_i\|:\sum _{i=1}^mS_i\circ T_i=\mathrm{Id}_X\bigg \},
$$ by using a compactness and Carath\'eodory's argument.

One of the most commonly studied problems in the theory of Banach spaces is to determine the order of growth of $d(X,Y)$ between two arbitrary Banach spaces. A trivial consequence of John's theorem(see \cite{John1948}) is that $d(X,\ell _2^n)\leq \sqrt{n}$ for any $X$, and hence, $d(X,Y)\leq n$ for any spaces $X,Y$, by factorizing through $\ell _2^n$. On the other hand, Gluskin's theorem(see \cite{Gluskin}) proves that there are spaces $X,Y$ such that $d(X,Y)\geq cn$ for some absolute constant $c>0$. His approach relied on choosing these spaces at random, by identifying their unit balls with random Gaussian polytopes and showing that with probability close to 1, $d(X,Y)\geq cn$. In contrast, N. Tomczak-Jaegermann showed in \cite{jaegermann84} that for such Gluskin-type spaces, one has $d_w(X,Y)=O(\sqrt{n})$. In fact, Rudelson shows in \cite{rudelson95} that we can find spaces $X,Y$ such that $d_w(X,Y)=O(1)$ and $d(X,Y)\geq cn$ for some absolute constant $c>0$, which implies that the two distances can essentially differ even by a margin proportional to the dimension; the maximal possible. We refer the reader to the recent survey \cite{surveybanachmazur} for more information on these facts. The main open problem in this area is to determine the maximal weak distance between two arbitrary Banach spaces. In \cite{rudelson95} Rudelson shows that for any Banach spaces of dimension $n$, one has 
$$d_w(X,Y)\leq Cn^{13/14}\log ^{15/7}(n+1),$$
for some absolute constant $C>0$.
His method uses a trichotomy argument on embeddings of $\ell _\infty^k$ onto $Y$ or $Y^*$ and of $\ell _2^k$ into $Y$, where $k$ is large enough and the distortion is controlled. 

In this paper, we refine this approach, providing an improved version of this trichotomy, which uses mainly techniques from \cite{VershyninJohnDecompos} and \cite{Rudelson2004}, which help us improve the dimension of the embeddings, while keeping the same distortion. Moreover, a Hahn-Banach argument allows us to gain a polynomial factor, while a direct estimation of the weak distance of an arbitrary Banach space $X$ of dimension $n$ with $\ell _{\infty}^k$ and $\ell _2^k$, for $k\leq n$ is used to simplify and improve the previous approach. Our main results are the following.
\begin{theorem}\label{trichotomy}
     Let $X$ be a normed space of dimension $n\geq 2$. Then for every $1\leq K\leq \sqrt{n}$, at least one of the following holds
    \begin{enumerate}
        \item $X$ contains a subspace of dimension $m\geq cK\sqrt{n}$ which is $CK\sqrt{\log n}$-isomorphic to $\ell _{\infty}^m$.
        \item $X^*$ contains a subspace of dimension $m\geq cK\sqrt{n}$ which is $CK\sqrt{\log n}$-isomorphic to $\ell _{\infty}^m$.
        \item $X$ contains a $C\log n$-complemented $4$-Euclidean subspace of dimension $m\geq cK^2/\log n$.
    \end{enumerate}
    Here $c,C>0$ are universal constants. 
\end{theorem}
\begin{theorem}\label{main theorem}
    Let $X,Y$ be Banach spaces of dimension $n\geq 2$. There exists an absolute constant $C>0$ such that 
    $$d_w(X,Y)\leq Cn^{5/6}\log^{5/6} n.$$
\end{theorem}
It is conjectured in \cite{rudelson95} and \cite{surveybanachmazur} that $d_w(X,Y)=O(\sqrt{n})$ for any Banach spaces $X,Y$ of dimension $n$, perhaps modulo logarithmic factors. It seems, though, that proving this conjecture requires new ideas involving a simultaneous control of both spaces, instead of applying a trichotomy argument to one of the spaces. We start by introducing some notation.
\subsection*{Notation.}
We use standard notation throughout this paper. We denote by $\ell_2^n$ the Euclidean space $(\R^n,|\cdot |)$, where $|\cdot |$ stands for the Euclidean norm, and by $\ell _{\infty}^n$ the space $(\R^n,\|\cdot \|_{\infty})$, $n\geq 1$. The letters $X,Y,E,Z$ stand for finite-dimensional Banach spaces, which we may always identify by $(\R^n,\|\cdot \|)$ for some norm. For a linear operator $u:X\to Y$ we denote by $\|u\|$ its operator norm defined by $\|u\|=\sup _{\|x\|\leq 1}\|u(x)\|$. For any normed space $X$, we write $X^*$ for its dual space, which we can identify by $(\R ^n,\|\cdot \|_*)$ where $\|u\|_*=\sup _{\|x\|\leq 1}\langle u,x \rangle$. Given an orthonormal basis $(e_i)_{1\leq i \leq n}$, the Hilbert-Schmidt norm of an operator $T:\R^n\to \R^k$ is defined as $\|T\|^2_{\mathrm{HS}}=\sum _{i=1}^n\|T(e_i)\|_2^2$. We also denote the $\ell$-norm of $X$ by $$\ell _X(u)=\mathbf{E}\bigg \|\sum _{i=1}^ng_iu(e_i)\bigg \| ,$$ where $u:\ell _2^n\to X$ is a linear operator, $g_k$ are independent Gaussian variables and $(e_i)_{1\leq i \leq n}$ is the standard basis of $\ell _2^n$. For a convex body $K\subset \R ^n$ whose interior contains the origin, we denote its polar body by $K^{\circ}=\{y\in \R ^n:\langle y,x\rangle \leq 1\ \text{for every }x\in K\}$. If $K$ is also symmetric, let $\|\cdot \|_K$ be the norm whose unit ball is $K$, where $\|t\|_K=\sup _{x\in K^{\circ}}\langle t,x\rangle$. The letters $c,C,c',\tilde{C}$ stand for absolute positive constants independent of the dimension and $f=O(g)$ means that there is $C>0,n_0\in \mathbb{N}$ such that $f(n)\leq Cg(n)$ for every $n\geq n_0$. 
\section{Factorization through classical spaces}
We first notice that if $X,Y,E$ are Banach spaces of any dimension, one has $$q(X,Y)\leq q(X,E)q(E,Y).$$ 
To see this, consider an arbitrary factorization of $Y,E$ with $I_k:E\to Y,J_k:Y\to E$ so that $\sum_k J_k\circ I_k=\mathrm{Id}_E$. Then it is clear that $q(X,Y)\leq q(X,E)\sum_k\|I_k\|\|J_k\|$. Taking infimum over all such maps $I_k,J_k$ we obtain the above-mentioned inequality. 

We note also that for any $X,Y$ we have $q(X,Y)=q(X^*,Y^*)=q(X^{**},Y^{**})$ because any factorization $\mathrm{Id}_X=\sum _jA_jB_j$ of $X$ through $Y$  induces a factorization $\mathrm{Id}_{X^*}=\sum _jB_j^*A_j^*$ of $X^*$ through $Y^*$ of the same cost. The second equality holds due to the fact that any finite dimensional Banach spaces are reflexive.

Our first goal is to estimate the weak distance between a Banach space $X$ of dimension $n\geq 1$ and $\ell_{\infty}^k$, with $k\leq n$. 
We will use the following useful lemma, proved in \cite{jaegermann84}, which allows us to factorize the identity operator of any Banach space through $\ell _{\infty}^n$ by controlling the total factorization cost by $\sqrt{n}$.
\begin{lemma}\label{Jeagermann decomposition}
    Let $X$ be a Banach space of dimension $n\geq 1$. There exists a decomposition of the identity operator of $X$, $\mathrm{Id}_X=\sum _{j=1}^NB_j\Delta_jA_j$, so that for every $j$, $\|A_j\|\leq 1,\|B_j\|\leq 1,\Delta _j=\mathrm{diag}(\Delta _j^1,\dots, \Delta _j^n)$ and $$\sum _{j=1}^N\|\Delta _j\|\leq C\sqrt{n}.$$
\end{lemma}
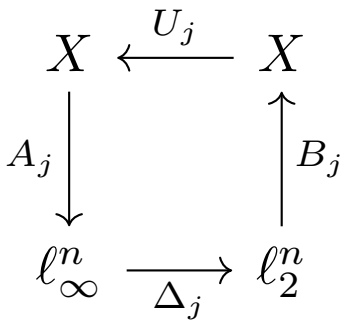
\begin{figure}[htbp]\label{figure for Jeagermann decomposition}
  \centering
  \begin{tikzcd}[sep={4em,between origins}]
    X \arrow[d, "A_j"']                   & X \arrow[l, "U_j"'] \\
    \ell_\infty^n \arrow[r, "\Delta_j"']  & \ell_2^n \arrow[u, "B_j"']
  \end{tikzcd}
  \caption{The diagram of the decomposition in Lemma \ref{Jeagermann decomposition}.}
\end{figure}
We can now prove the following proposition which is the main ingredient in the proof of Theorem \ref{main theorem}.
\begin{proposition}\label{factorization through the cube}
    For any $1\leq k\leq n$ we have $$q(X,\ell _{\infty}^k)\leq C\frac{n}{\sqrt{k}}$$ for some absolute constant $C>0$. In particular, $q(X,\ell _{\infty}^n)\leq C\sqrt{n}$.
\end{proposition}
\begin{proof}
    We consider a partition $I_1,\dots,I_r$ of the set $\{1,\dots,n\}$ such that $|I_s|\leq k$ for every $1\leq s\leq r$ and $r\leq \lceil n/k\rceil$. For any $1\leq s\leq r$, we consider the projection $π_s:\ell_{\infty}^n\to \ell_{\infty} ^k$, where $\pi _s(x)=(x_s)_{s\in I_s}$ and the inclusion $ι_s:\ell_{\infty}^k\to \ell_{\infty}^n$ which pads with zeros the coordinates $j\notin I_s$. It is easy to see that for any $s$, we have $\|\pi _s\|\leq 1,\|\iota_s \|\leq 1$. By Lemma \ref{Jeagermann decomposition} there are maps $A_j,B_j,\Delta _j:1\leq j\leq N$ such that $\|A_j\|\leq1,\|B_j\|\leq 1$, $\Delta _j:\ell_{\infty}^n\to \ell _2^{n},\Delta _j=\mathrm{diag}(\Delta _j^1,\dots,\Delta _j^n)$ , $\mathrm{Id}_X=\sum _{j=1}^NB_j\Delta _jA_j$ and $$\sum _{j=1}^N\|\Delta_j\|=\sum _{j=1}^N\bigg (\sum_{i=1}^n|Δ_j^i|^2\bigg )^{1/2}\leq C\sqrt{n}.$$
    We observe that for every $1\leq s\leq r$ and $1\leq j\leq N$ we have $\|\Delta _j|_{I_s}\|^2=\sum_{i\in I_s}|\Delta _j^i|^2 $ and that the identity operator of $X$ can be factorized through $\ell _{\infty}^k$ by $\mathrm{Id}_X=\sum _{s=1}^r\sum _{j=1}^N(B_j\Delta _jι_s)(\pi _sA_j)$ with total cost 
    \begin{align*}q(X,\ell _{\infty}^k)&\leq \sum _{s=1}^r\sum _{j=1}^N\|\Delta _j|_{I_s}\|\overset{C-S}{\leq }\sqrt{r}\sum _{j=1}^N\bigg (\sum _{s=1}^r\|\Delta _j|_{I_s}\|^2\bigg )^{1/2}\\&=\sqrt{r}\sum _{j=1}^N\bigg (\sum _{i=1}^n|\Delta _j^i|^2\bigg )^{1/2}\leq C\sqrt{rn}\leq C'\frac{n}{\sqrt{k}}.\end{align*}
\end{proof}
Using the same idea, one can prove the same bound for the weak factorization norm to a Euclidean space.
\begin{lemma}\label{factorization through Euclidean}
    For any $1\leq k\leq n$ we have $$q(X,\ell _{2}^k)\leq C\frac{n}{\sqrt{k}}$$ for some absolute constant $C>0$. 
\end{lemma}
\begin{proof}
    The proof is essentially the same as in Lemma \ref{factorization through the cube}. The only modification here is that we define the projection and inclusion maps $\tilde{\pi}_s:\ell _2^n\to \ell _2^k,\tilde{\iota}_s:\ell _2^k\to \ell _2^n$ in the Euclidean spaces and we consider the factorization $\mathrm{Id}_X=\sum _{s=1}^r\sum _{j=1}^N(B_j\tilde{\iota} _s)(\tilde{\pi} _s\Delta _jA_j)$. The computations are the same as in Lemma \ref{factorization through the cube} and the conclusion follows.
\end{proof}
Our goal now is to prove the improved version of the trichotomy stated in \cite{XORgames}. For this purpose, we will use two theorems proved in \cite{VershyninJohnDecompos} and \cite{Rudelson2004}. The first theorem allows us to select a large subset of indices from a given decomposition of the identity such that, after applying a suitable operator, the resulting subsystem is equivalent to an orthogonal system, with quantitative control on both the equivalence constant and the norms of the selected vectors.
\begin{citedtheorem}[Theorem 3.3 in \cite{VershyninJohnDecompos}]\label{Vershynin's theorem}
    Let $\mathrm{Id}_{\ell _2^n}=\sum_{i=1}^my_i\otimes y_i$ be a decomposition of the identity on $\ell _2^n$, and $T$ be a norm-one linear operator such that $\|T\|^2_{\mathrm{HS}}=k$. Then for any integer $r<k$ there exists a set of indices $J$ with $|J|=r$ such that 
    \begin{enumerate}
        \item The system $(Ty_j)_{j\in J}$ is $C(r/k)$-equivalent to an orthogonal basis in $\ell _2^J$,
        \item $\|Ty_j\|\geq c\sqrt{\frac{k-r}{n}}\|y_j\|$ for every $j\in J$.
    \end{enumerate}
\end{citedtheorem}
The second theorem allows us to select, with high probability, a coordinate subspace on which the geometry of the projected set can be controlled by a combination of an $\ell_1$-component and a Euclidean component. 

For a convex symmetric body $K\subseteq \R ^n$ we denote
$$ρ(K)=\mathbf{E}\bigg \| \sum _{j=1}\e_je_j \bigg \|_K=\mathbf{E} \sup _{x\in K^{\circ}}\sum _{j=1}^n\e_jx_j.$$ It is known (see \cite{MilmanGideon}) that $ρ(K^{\circ})\leq c\ell(K^{\circ})$ for some absolute constant $c>0$. Here $\ell (K)$ is the $\ell$-norm of the identity operator from $\ell _2^n$ to the space whose unit ball is $K$.
\begin{citedtheorem}[Theorem 3.2 in \cite{Rudelson2004}]\label{RudelsonRandomproj}
    Let $K\subset B_2^n$ be a closed set and let $0<\delta <1$. Let $P_I$ be a random coordinate projection, that is, $P_I(x_1,\dots ,x_n)=(\delta _1x_1,\dots,\delta_nx_n)$, where $\delta_1,\dots,\delta_n$ are i.i.d Bernoulli random variables with expectation $\delta$ and $I=\{j:\delta_j=1\}$. Then with probability at least $9/10$ one has
    $$P_IK\subset c\cdot \big(ρ(K^{\circ})B_1^I+\sqrt{\delta}B_2^I\big ).$$
\end{citedtheorem}

We now prove Theorem \ref{trichotomy}, which is an improved version of the trichotomy stated in \cite{XORgames} as Theorem 20. The main improvement is the extraction of a subspace of larger dimension in cases (i) and (ii) while keeping the same distortion. Our argument is based on Theorems \ref{RudelsonRandomproj} and \ref{Vershynin's theorem}.
\begin{theoremrestated}{trichotomy}[restated]
    Let $X$ be a normed space of dimension $n\geq 2$. Then for every $1\leq K\leq \sqrt{n}$, at least one of the following holds
    \begin{enumerate}
        \item $X$ contains a subspace of dimension $m\geq cK\sqrt{n}$ which is $CK\sqrt{\log n}$-isomorphic to $\ell _{\infty}^m$.
        \item $X^*$ contains a subspace of dimension $m\geq cK\sqrt{n}$ which is $CK\sqrt{\log n}$-isomorphic to $\ell _{\infty}^m$.
        \item $X$ contains a $C\log n$-complemented $4$-Euclidean subspace of dimension $m\geq cK^2/\log n$.
    \end{enumerate}
    Here $c,C>0$ are universal constants. 
\end{theoremrestated}
\begin{proof}
    By the $MM^*$ estimate (see Theorem 3.11 in \cite{Pisier89}), we may assume that \begin{align}\ell_X(\mathrm{\mathrm{Id}})\leq C\sqrt{n \log n} \quad \text{and} \quad \ell _{X^*}(\mathrm{Id})\leq C\sqrt{n \log n} \label{l position}.\end{align}
    We are going to show the following dichotomy for a Banach space $X$ for which \eqref{l position} holds, and we will apply it to both $X$ and $X^*$.
    One of the following holds true.
    \begin{enumerate}
        \item $X$ contains a subspace of dimension $r\geq cK\sqrt{n}$ that is $CK\sqrt{\log n}$-isomorphic to $\ell_{\infty}^r$
        \item There is a subspace $F_1\subseteq \ell _2^n$ of dimension $m\geq 2n/3$ such that
        $$\|\mathrm{Id}_{F_1}:F_1\to X\|\leq \frac{\sqrt{n}}{K}.$$
    \end{enumerate}
    
    Let $\mathcal{E}=T(B_2^n)$ be the John ellipsoid of $X$ and $(e_i)_{1\leq i\leq n}$ be an orthonormal basis of $\ell _2^n$ such that $T(e_i)=\lambda _ie_i$, where $λ_1\leq λ_2\leq \dots \leq λ_n$ are the lengths of the semiaxes of $\mathcal{E}$.
    We distinguish two cases.
    
\textit{Case (i)}: $\lambda_{n/3}\leq K/\sqrt{n}$. Let $E=\mathrm{span}\{e_i:1\leq i \leq n/3\}$ and $P_E$ be the orthogonal projection onto $E$. In this case, we work on the space $\tilde{X}=(\R^n,\|\cdot \|_{\tilde{X}})$ where $\|x\|_{\tilde{X}}:=\|T(x)\|_X$, whose John ellipsoid is $B_2^n$. By John's Theorem (see \cite{Henkellips}), there are contact points $x_j\in \partial B_2^n\cap \partial B_{\tilde{X}}$ such that the identity operator of $\ell _2^n$ can be decomposed as 
$$\mathrm{Id}_{\ell _2^n}=\sum _{i=1}^Nc_ix_i\otimes x_i, \quad c_i>0,$$
where $(x_i\otimes x_i)(z):=\langle x_i,z\rangle x_i$. We apply Theorem \ref{Vershynin's theorem} to the projection $P_E$ and to the points $y_i=\sqrt{c_i}x_i$, for which we have $\|P_E\|^2_{\mathrm{HS}}=\sum _{j=1}^n\|P_Ee_j\|_2^2=n/3$ to obtain a set of indices $J$ of cardinality $|J|=l=\lfloor n/6 \rfloor $ and such that 
\begin{enumerate}
    \item The system $(P_Ex_j/\|P_Ex_j\|_2)_{j\in J}$ is $C$-equivalent to an orthonormal basis in $\ell _2^J$,
    \item $\|P_Ex_j\|_2\geq c\sqrt{\frac{k-l}{n}}\|x_j\|_2 \geq c_0$ for every $j\in J$.
\end{enumerate}
Notice that these two conditions imply that for any $b=(b_j)_{j\in J}$ we have
\begin{align}\bigg \|\sum_{j\in J}b_jP_Ex_j\bigg \|_2\geq \frac{1}{C}\bigg (\sum _{j\in J}|b_j|^2\|P_Ex_j\|_2^2\bigg )^{1/2}\geq α\|b\|_2.\label{eq:thirdpr}\end{align}
Set $F=\mathrm{span}\{P_Ex_j:j\in J\}$ and let $P_F$ be the orthogonal projection onto $F$.
The idea is first to construct an operator $Q:\R^n\to \R ^J$ such that 
\begin{enumerate}
    \item $\alpha e_j\in QT(B_{X^{*}})$ for every $j\in J$
    \item $\ell_{\tilde{X}} (Q^*)=\ell _X(TQ^*)\leq CK\sqrt{\log n}$
    \item $\|Qz\|_2\leq \|P_Ez\|_2\leq \|z\|_2$ for every $z\in \R ^n$.
\end{enumerate}
The first property guarantees $αB_1^J\subset QT(B_{X^*})$, and the third property guarantees $QT(B_{X^*})\subseteq B_2^J$. We may then apply Theorem \ref{RudelsonRandomproj} to the body $K_1=QT(B_{X^*})\subseteq B_2^J$ with $\delta =c_0K/\sqrt{l}$. Notice that the second property of the operator $Q$ makes sure that $\ell (K_1^\circ)=\ell _{\tilde{X}}(Q^*)\leq CK\sqrt{\log n}$. Since the random variable $|I|$ is highly concentrated around its mean $\delta l$, by Theorem \ref{RudelsonRandomproj}, there is $I\subseteq J$ with $2c_0K\sqrt{l}\geq r=|I|\geq \frac{c_0}{2}K\sqrt{l}$ such that
$$\alpha B_1^I\subseteq P_IQT(B_{X^*})\subseteq C\bigg (K\sqrt{\log n}B_1^I+\sqrt{K/\sqrt{l}}B_2^I\bigg)\subseteq C'K\sqrt{\log n} B_1^I.$$
Indeed, the left inclusion is not affected by applying the random projection $P_I$ since each coordinate will be either preserved or will become zero, while on the right hand side we use $B_2^I\subseteq \sqrt{r}B_1^I$.
By polarity, by choosing $U=(P_IQT)^*$, and since $B_X=B_{X^{**}}$, we obtain
$$(C'K\sqrt{\log n})^{-1}B_{\infty}^I\subseteq U^{-1}(B_X)\subseteq α^{-1}B_{\infty}^I,$$
which means that $X$ admits an embedding of $\ell _{\infty}^r$ with dimension $r\geq cK\sqrt{n}$ and with distortion $C''K\sqrt{\log n}$.
It remains to define the operator $Q:\R^n\to \R ^J$. For every $z\in \R^n$, there are coordinates $b=(b_j)_{j\in J}$ such that $P_Fz=\sum _{j\in J}b_jP_Ex_j$. We define $Qz=\alpha (b_j)_{j\in J}$.
It is easy to check that the three properties hold for $Q$: For property (i) we see that by the definition of $Q$ and since $P_Fx_j=P_Ex_j$, we have $Qx_j=αe_j$. Since every $x_j\in B_{\tilde{X^*}}=T(B_X^*)\subseteq B_2^n$, we have $αe_j\in QT(B_{X^*})$.     

Property (iii) holds by \ref{eq:thirdpr} and for property (ii) we write
\begin{align}
   \ell_{\tilde{X}}(Q^*)&=\ell _X(TQ^*)\\&\leq \ell _X(\mathrm{Id})\cdot \|TQ^*:\ell _2^J\to \ell _2^n\|\\&=\ell _X(\mathrm{Id})\cdot \|QT:\ell _2^n\to \ell _2^J\|\\&\leq \ell _X(\mathrm{Id)}\cdot \|P_ET:\ell _2^n\to \ell _2^n\|\\&\leq C\sqrt{n \log n}\cdot \frac{K}{\sqrt{n}}=CK\sqrt{\log n},
\end{align}
where we used the property that $\|P_ET:\ell _2^n\to \ell _2^n\|=λ_{n/3}\leq K/\sqrt{n}$.

\textit{Case (ii)}: $λ_{n/3}>K/\sqrt{n}$. Let $F_1=\mathrm{span}\{e_i:i>n/3\}$. In this case, for every $x\in F_1$, since $T(B_2^n)\subseteq B_X$ we have
$$ \|x\|_X\leq \|T^{-1}x\|_2\leq \frac{\sqrt{n}}{K}\|x\|_2.$$
Hence, for the identity operator in $F_1$ we have
$$\|\mathrm{Id}_{F_1}:F_1\to X\|\leq \frac{\sqrt{n}}{K},$$
which completes the proof of the dichotomy.

We now apply the above dichotomy to the space $X^*$, which also satisfies \eqref{l position}. If case (i) occurs for either $X$ or $X^*$, then $X$ or $X^*$ contains a subspace of dimension $r\geq cK\sqrt{n}$ that is $CK\sqrt{\log n}$-isomorphic to $\ell _{\infty}^r$.

If case (ii) holds for both $X$ and $X^*$, then we obtain subspaces $F_1,F_2\subseteq \ell _2^n$ of dimension at least $2n/3$ such that 
$$\|\mathrm{Id}_{F_1}:F_1\to X\|\leq \frac{\sqrt{n}}{K} \quad \text{and} \quad \|\mathrm{Id}_{F_2}:F_2\to X^*\|\leq \frac{\sqrt{n}}{K}.$$
We set $F=F_1\cap F_2$, which is a subspace of dimension $\dim F\geq n/3$, and following the remainder of the proof of Theorem 20 in \cite{XORgames}, Case (ii), we obtain a $C\log n$-complemented $4$-Euclidean subspace of $X$ of dimension $m\geq cK^2/\log n$.

\end{proof}

\section{Proof of Theorem \ref{main theorem}}
\begin{proof}
    We are going to apply Theorem \ref{trichotomy} to the space $Y$ for a parameter $K$ to be optimized later. 
    
    \textit{Case (i)}: $Y$ contains a subspace $Z$ of dimension $m\geq cK\sqrt{n}$ that is $CK\sqrt{\log n}$-isomorphic to $\ell _{\infty}^m$. This means that there exist operators $u:\ell _{\infty}^m\to Z,v:Z\to \ell _{\infty}^m$ such that $\|u\|\cdot \|v\|\leq CK \sqrt{\log n}$. Since the space $\ell_{\infty}^m$ is $1$-injective, by Hahn-Banach there exists an extension of $v$, $\tilde{v}:Z\to \ell _{\infty}^m$ such that $\|\tilde{v}\|=\|v\|$ and $\mathrm{Id}_{{\ell_{\infty}^m}}=\tilde{v}\circ (\mathrm{Id}_Y|_Z)\circ u$ is a factorization of the identity of $\ell _{\infty}^m$ through $Y$ with cost at most $\|\tilde{v}\|\|u\|\leq CK\sqrt{\log n}$. Hence we have the estimate
    \begin{align}
        q(X,Y)\leq CK\frac{n}{\sqrt{m}}\sqrt{\log n}=C'n^{3/4}\sqrt{K}\sqrt{\log n}.
    \end{align}
    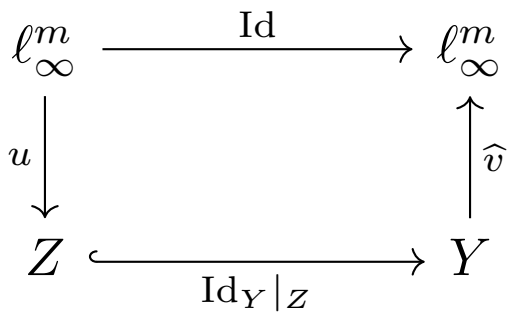
\begin{figure}[htbp]
  \centering
  \begin{tikzcd}[sep={4em,between origins}]
    \ell_\infty^m
      \arrow[rr, "\mathrm{Id}"]
      \arrow[d, "u"']
      & & \ell_\infty^m \\
    Z \arrow[rr, hook, "\mathrm{Id}_Y|_Z"']
      & & Y \arrow[u, "\widehat v"']
  \end{tikzcd}
  \caption{The factorization of $\mathrm{Id}_{\ell_\infty^m}$
    through $Y$ in the cube case.}
  \label{fig:cube-through-Y}
\end{figure}

\textit{Case (ii)}: $Y^*$ contains a subspace of dimension $m\geq cK\sqrt{n}$, $CK\sqrt{\log n} $-isomorphic to $\ell_{\infty} ^m$. The same argument as in the previous case gives us $q(X^*,Y^*)\leq C'n^{3/4}\sqrt{K}\sqrt{\log n}$ and since $q(X,Y)=q(X^*,Y^*)$, we get $$q(X,Y)\leq C'n^{3/4}\sqrt{K}\sqrt{\log n}.$$

\textit{Case (iii):} $Y$ contains a $C\log n$-complemented $4$-Euclidean subspace $E$ of dimension $m\geq cK^2/\log n$. This means that there are operators $\tilde{u}:\ell _2^m\to E,\tilde{v}:E\to \ell _2^m$ such that $\tilde{v}\circ P_E\circ \mathrm{Id}_Y|_E\circ  \tilde{u}=\mathrm{Id}_{\ell _2^m}$ and $\|\tilde{u}\|\|\tilde{v}\|\leq 4$. Then we write
\begin{align}
    q(X,Y)\leq q(X,\ell _2^m)\|\tilde{v}\|\|\tilde{u}\|\|P_E\|\leq 4C\frac{n}{\sqrt{m}}\cdot \log n=C'\frac{n\log^{3/2} n}{K}. 
\end{align}
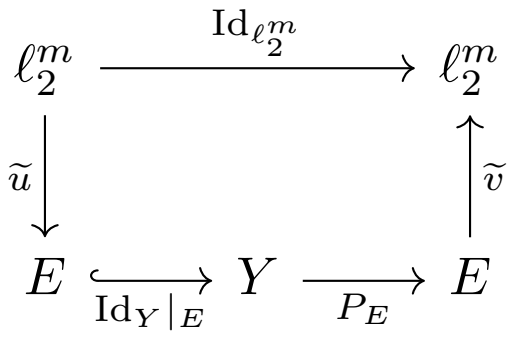
\begin{figure}[htbp]
  \centering
  \begin{tikzcd}[sep={4em,between origins}]
    \ell_2^m
      \arrow[rr, "\mathrm{Id}_{\ell _2^m}"]
      \arrow[d, "\widetilde u"']
      & & \ell_2^m \\
    E \arrow[r, hook, "\mathrm{Id}_Y|_E"']
      & Y \arrow[r, "P_E"']
      & E \arrow[u, "\widetilde v"']
  \end{tikzcd}
  \caption{The factorization of $\mathrm{Id}_{\ell_2^m}$
    through $Y$ in the Euclidean case.}
  \label{fig:euclidean-through-Y}
\end{figure}
Balancing the two terms by choosing $K=C''n^{1/6}\log ^{2/3}n$ we obtain the estimate 
$$q(X,Y)\leq \tilde{C}n^{5/6}\log^{5/6} n.$$
Switching the roles of $X,Y$ and applying the same trichotomy to the space $X$, we finally derive the estimate
$$d_w(X,Y)\leq Cn^{5/6}\log^{5/6} n.$$

\end{proof}

\section*{Acknowledgments}
The author is grateful to Guillaume Aubrun for his
continuous support, valuable suggestions and many fruitful
discussions.

\bibliography{bibliographyweak}{}
\bibliographystyle{acm}
\end{document}